\documentclass[12pt]{article}
\usepackage{amsthm}
\usepackage{amsmath}
\usepackage{amsfonts}
\usepackage{amssymb}
\usepackage{graphicx}
\usepackage{tikz}
\usepackage{nicematrix}
\usetikzlibrary{decorations.pathreplacing,calligraphy}
\usepackage{color}
\usepackage[english]{babel}
\usepackage[utf8]{inputenc}

\theoremstyle{plain}   
\newtheorem{theorem}{Theorem}[section]
\newtheorem{proposition}{Proposition}[section]

\newtheorem{lemma}{Lemma}[section]

\newtheorem{problem}{Problem}[section]

\newtheorem{remark}{Remark}[section]
\newtheorem{definition}{Definition}[section]

\def\Q{\ns Q}
\def\R{\ns R}
\def\O{\ns O}

\def\j{\mbox{\boldmath $j$}}
\def\p{\mbox{\boldmath $p$}}

\def\vec0{\mbox{\boldmath $0$}}

\def\A{\mbox{\boldmath $A$}}

\def\I{\mbox{\boldmath $I$}}
\def\J{\mbox{\boldmath $J$}}

\def\O{\mbox{\boldmath $O$}}

\def\S{\mbox{\boldmath $S$}}

\def\I{\mbox{\boldmath $I$}}
\def\J{\mbox{\boldmath $J$}}

\def\Q{\mbox{\boldmath $Q$}}
\def\R{\mbox{\boldmath $R$}}

\def\1{\mbox{\boldmath $1$}}

\newcommand{\tr}[1]{\mathrm{Tr\,}#1}
\newcommand{\dist}{\mathrm{dist}}

\newcommand{\notsquare}{
  \mathrel{
    \ooalign{
      $\square$\cr
      \hidewidth\raise.225ex\hbox{$/$}\hidewidth
    }
  }
}

\newcommand{\address}[1]{#1}
\begin{document}
\title{Graphs with repeats and outliers}	
\author{ Nacho L\'opez $^{a}$ \\ \texttt{\footnotesize nacho.lopez@udl.cat}   
\and Josep M. Miret $^{a}$ \\ \texttt{\footnotesize josepmaria.miret@udl.cat}
        \and Jordi Pujol\`as $^{a}$ \\ \texttt{\footnotesize jordipujolas@udl.cat}
        \and James Tuite $^{b,c,d}$ \\ \texttt{\footnotesize james.t.tuite@open.ac.uk}
  }

\maketitle	

\address{
\noindent
$^a$ Departament de Matem\`atica, Universitat de Lleida, Lleida, Spain \\
    $^b$ School of Mathematics and Statistics, Open University, UK\\
	$^c$ Department of Informatics and Statistics, Klaip\.{e}da University, Lithuania\\
    $^d$ Faculty of Mathematics and Informatics, Vilnius University, Lithuania \\
    
}

\begin{abstract}
Almost Moore graphs and excess-one graphs are approximations of Moore graphs in which the orders are allowed to differ from the Moore bound by one unit. The study of these graphs exploits the properties of repeat and outlier vertices, respectively. An alternative relaxation of the Moore graph conditions is provided by radial Moore graphs, which have the same order as Moore graphs but possess a distance-preserving spanning tree only for certain vertices. In this paper, we combine these two approaches to give a new approximation to Moore graphs, the $\pm 1$-radial Moore graphs, in which the graph has order equal to the Moore bound and each vertex may have a unique outlier and repeat vertex. We show that there is a unique $\pm 1$-radial Moore graph with radius 2 for which the repeat and outlier functions commute.
\end{abstract}


\section{Introduction}

The degree/diameter problem for graphs asks for the largest possible number of vertices $n$ in a graph with maximum degree $d$ and diameter $k$. For $1 \leq t \leq k$, there are at most $d(d-1)^{t-1}$ vertices at distance $t$ from a fixed vertex of such a graph, yielding the upper bound 
\begin{equation}\label{eq:moorebound}
n\leq M(d,k)=1+d+d(d-1)+\cdots+d(d-1)^{k-1},
\end{equation}
where $M(d,k)$ is known as the {\em Moore bound} for graphs. {\em Moore graphs} are those with order attaining the bound in Inequality~\eqref{eq:moorebound}. A Moore graph is necessarily a geodetic graph, that is, each pair of vertices is joined by a unique shortest path, and all vertices have the same degree $d$ and eccentricity $k$. Using spectral properties of the adjacency matrix, Hoffman and Singleton proved in their seminal paper~\cite{hoffman60} that Moore graphs of diameter $2$ may exist only for degrees $d \in \{2,3,7,57\}$. These graphs do exist for the three smallest cases, but the question of the existence of a Moore graph of diameter $2$ and degree $d=57$ remains one of the biggest open problems in this area. Trivially, the cycle graph $C_{2k+1}$ is a Moore graph for $d = 2$ and any diameter $k \geq 2$. Hoffman and Singleton also showed that there are no Moore graphs with diameter $k = 3$ and degree $d > 2$. The classification of Moore graphs of diameter $k > 3$ was concluded by Damerell~\cite{damerell73}, who used the theory of distance-regularity to prove their non-existence for $d \geq 3$, an independent proof of which was also given by Bannai and Ito~\cite{bannai73}.

Due to the scarcity of Moore graphs, it is of interest to find graphs that in some sense approximate Moore graphs. One such possibility is to ask for $d$-regular graphs with order equal to the Moore bound $M(d,k)$, radius $k$ and diameter $k+1$, i.e.\ the conditions on a Moore graph are relaxed by allowing some vertices to have eccentricity $k+1$. These graphs are known as {\em radial Moore graphs\/}. The study of the existence of (undirected) radial Moore graphs was initiated by Conde et al.\ ~\cite{CCEGL2010}, in which they give a construction of radial Moore graphs of diameter $k = 3$ for all values of the degree $d$. Radial Moore graphs of diameter $4$ also exist for every value of $d$ (see~\cite{EXOO20121507,Knor2007SmallRadially,knor2012}). The existence of radial Moore graphs for any value of $k$ and large enough $d$ has been proved in~\cite{GOMEZ201515}. This problem has also been addressed in the directed~\cite{Knor96} and mixed~\cite{CERESUELA2023113525} versions.

\begin{figure}[ht]
\begin{center}
\begin{tabular}{cc}
\includegraphics*[scale=0.7]{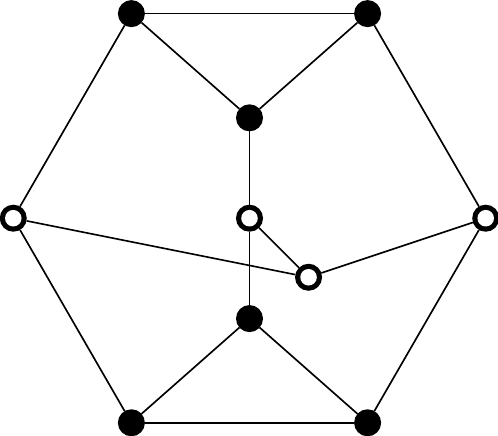} & \includegraphics*[scale=0.6]{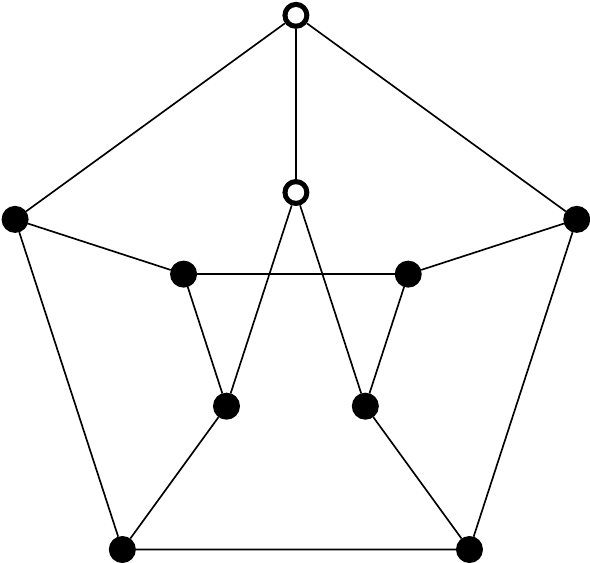} \\
$G_1$ & $G_2$
\end{tabular}    
\end{center}\caption{Two radial Moore graphs of degree $d=3$ and radius $k=2$. Central vertices are depicted in white.}
        \label{fig:enumeration_d3r2}
\end{figure}

\subsection*{Notation and terminology}\label{sec:mrm}

Let $G=(V,E)$ be a connected graph. The {\em degree} of a vertex $v$, denoted by $d(v)$, is the number of edges incident to $v$. If $d(v)=d$ for all $v \in V$, then $G$ is said to be {\em regular\/} of degree $d$ (or simply {\em $d$-regular}). We will write $u \sim v$ if $uv$ is an edge of $G$.
A {\em walk\/} of length $\ell\geq 0$ from $u$ to $v$ is a sequence of $\ell+1$ vertices $u_0u_1\dots u_{\ell-1}u_\ell$ such that $u=u_0$, $v=u_\ell$ and $u_i \sim u_{i+1}$ for $0 \leq i \leq \ell-1$. The walk is \emph{non-backtracking} if $u_i \not = u_{i+2}$ for $0 \leq i \leq \ell -2$ (that is, the walk does not follow an edge and then immediately retrace it). The \emph{distance} $\dist(u,v)$ from $u$ to $v$ is the length of a shortest path from $u$ to $v$. The {\em eccentricity\/} of a vertex $u$ is the maximum distance from $u$ to any vertex in $G$. The maximum distance between any pair of vertices is the {\it diameter} of $G$, that is, the maximum eccentricity among all vertices of $G$. The {\em radius}  of $G$ is the minimum eccentricity of the vertices of $G$ and a {\em central vertex} is a vertex with minimum eccentricity. The {\em adjacency matrix} $\A$ of $G$, with rows and columns indexed by the vertices of $G$, has entries $(\A)_{uv}=1$ if $u \sim v$ and $(\A)_{uv}=0$ otherwise. The {\em characteristic polynomial} $\Phi(\A)$ of $G$ is simply the characteristic polynomial of its adjacency matrix. Notice that $\Phi(\A) \in \mathbb{Z}[x]$.

\subsection*{Characteristic polynomial of a Moore graph}\label{sec:spec}
The spectrum of a Moore graph $G$ of order $n$ is well known, and it can be deduced from the fact that its adjacency matrix $\A$ satisfies a polynomial equation of the type $p(\A)=\J$, where $\J$ denotes the all-ones matrix.  For instance, if $\A$ is the adjacency matrix of a Moore graph of diameter $k = 2$ and degree $d$, then due to the uniqueness of non-backtracking walks of length at most two between any pair of distinct vertices, $\A$ satisfies $$(1-d)\I+\A+\A^2=\J,$$ where $\I$ is the identity matrix (note that for any vertex $u$ there are $d+1$ $u,u$-walks of length $\leq 2$, one of length zero and $d$ walks formed by following and retracing an edge incident with $u$). Hence, $\A$ satisfies the equation $F_2(\A)=\J$, where 
\begin{equation}\label{eq:matrixmix}
F_2(x)=x^2+x+(1-d).
\end{equation}

\section{Definition of $\pm 1$-radial Moore graphs}\label{sec:pm radial Moore graph}

Since radial Moore graphs are approximations of Moore graphs, one might expect that their adjacency matrices satisfy some equation similar to~\eqref{eq:matrixmix}. For instance, the adjacency matrices of the radial Moore graphs given in Fig.~\ref{fig:enumeration_d3r2} satisfy $F_2(\A) = \J'$ where $\J'$ resembles the all-ones matrix, but with some $1$'s replaced by either $2$'s or $0$'s (see Figure~\ref{specwinners}). There are two types of vertices in a radial Moore graph $G$ of radius $k$:

\begin{itemize}
    \item {\em Central vertices} have eccentricity $k$ and they behave like any vertex in a Moore graph in the sense that the corresponding distance-preserving spanning tree (the \emph{Moore tree}) looks the same.
    \item {\em Non-central vertices} have eccentricity $k+1$ and appear as a consequence of the relaxation of the diameter constraint in the definition of a Moore graph. 
\end{itemize}
The second type of vertices no longer preserve the uniqueness of the non-backtracking walks of length $\leq 2$, and this is reflected in the matrix $F_2(\A)$, as shown in the next proposition.

\begin{proposition}
Let $\A$ be the adjacency matrix of a radial Moore graph of degree $d \geq 3$ and radius $2$, having $c \geq 1$ central vertices. Then $F_2(\A)$ has $c$ all-ones rows and columns, and the remaining rows may also have positive or zero entries that sum to $1+d^2$.
\end{proposition}
\begin{proof}
Recall that $F_2(\A)_{uv}$ is precisely the number of non-backtracking $u-v$ walks of length $\leq 2$ in $G$, so the entries of $F_2(\A)_{uv}$ are either $0$ or a positive integer. Clearly, every row corresponding to a central vertex $u$ produces $F_2(\A)_{uv}=1$ for all $v$ in $G$, since by definition there is a unique non-backtracking $u,v$-walk of length $\leq 2$. 

On the other hand, since $G$ is $d$-regular, the all-ones vector $\j$ is an eigenvector of $\A$ with corresponding eigenvalue $d$. Therefore, $\j$ is also an eigenvector of $F_2(\A)$ with eigenvalue $F_2(d)=d^2+d+(1-d)=1+d^2$, which is precisely the Moore bound, as expected. From $F_2(\A)\j=(1+d^2)\j$ we find that all the rows of $F_2(\A)$ sum to $1+d^2$.
\end{proof}

\begin{figure}[t]
\begin{center}
\begin{tabular}{cc}
$
\left(\begin{array}{rrrrrrrrrr}
1 & 1 & 1 & 1 & 1 & 1 & 1 & 1 & 1 & 1 \\
1 & 1 & 1 & 1 & 1 & 1 & 1 & 1 & 1 & 1 \\
1 & 1 & 1 & 1 & 1 & 1 & 1 & 1 & 1 & 1 \\
1 & 1 & 1 & 1 & 1 & 1 & 1 & 1 & 1 & 1 \\
1 & 1 & 1 & 1 & 1 & 2 & 2 & 0 & 0 & 1 \\
1 & 1 & 1 & 1 & 2 & 1 & 2 & 0 & 1 & 0 \\
1 & 1 & 1 & 1 & 2 & 2 & 1 & 1 & 0 & 0 \\
1 & 1 & 1 & 1 & 0 & 0 & 1 & 1 & 2 & 2 \\
1 & 1 & 1 & 1 & 0 & 1 & 0 & 2 & 1 & 2 \\
1 & 1 & 1 & 1 & 1 & 0 & 0 & 2 & 2 & 1
\end{array}\right)$
&
$
\left(\begin{array}{rrrrrrrrrr}
1 & 1 & 1 & 1 & 1 & 1 & 1 & 1 & 1 & 1 \\
1 & 1 & 1 & 1 & 1 & 1 & 1 & 1 & 1 & 1 \\
1 & 1 & 1 & 2 & 0 & 1 & 1 & 1 & 1 & 1 \\
1 & 1 & 2 & 1 & 1 & 0 & 1 & 1 & 1 & 1 \\
1 & 1 & 0 & 1 & 1 & 2 & 1 & 1 & 1 & 1 \\
1 & 1 & 1 & 0 & 2 & 1 & 1 & 1 & 1 & 1 \\
1 & 1 & 1 & 1 & 1 & 1 & 1 & 2 & 0 & 1 \\
1 & 1 & 1 & 1 & 1 & 1 & 2 & 1 & 1 & 0 \\
1 & 1 & 1 & 1 & 1 & 1 & 0 & 1 & 1 & 2 \\
1 & 1 & 1 & 1 & 1 & 1 & 1 & 0 & 2 & 1
\end{array}\right)$
\\
  $F_2(\A_1)$   & $F_2(\A_2)$ \\
\end{tabular}
\caption{Evaluation of the polynomial $F_2(x)$ for the adjacency matrices of $G_1$ and $G_2$. Central vertices correspond to all-ones rows and columns in $F_2(\A)$. \label{specwinners}}
\end{center}
\end{figure}

For given values of degree $d$ and radius $k$, there can be so many radial Moore graphs (for example, for $d = 3, k = 3$ there are 1062 such graphs) that it is natural to rank them based on some measure of their closeness to the structure of a Moore graph, see~\cite{CCEGL2010,CERESUELA2023113525}. Here we propose a different approach, where we study those radial Moore graphs with the property that every non-central vertex has a unique vertex at maximum distance.  

\begin{definition}
A radial Moore graph $G$ of degree $d \geq 3$ and radius $k \geq 2$ is said to be a $\pm 1$-radial Moore graph if for each non-central vertex $u$ of $G$ there is a unique vertex $o(u)$ with $\dist (u,o(u)) > k$. 
\end{definition}

In the rest of the paper we examine $\pm 1$-radial Moore graphs with radius $k = 2$ and prove some properties of these graphs. Hence let $G$ be a $\pm 1$-radial Moore graph with degree $d$ and radius $k = 2$. Each non-central vertex $u$ of $G$ has a unique vertex $o(u)$ at distance $3$. Therefore the number of vertices at distance $2$ from $u$ is $d(d-1)-1$. Thus for each non-central vertex $u$ there must exist a unique vertex $r(u)$ with $\dist (u,r(u)) = 2$ such that there are exactly two different paths of length 2 from $u$ to $r(u)$. Following the terminology used in the study of excess graphs~\cite{MILLER2018161} and almost Moore graphs~\cite{G01}, we will call $o(u)$ and $r(u)$ the {\em outlier} and the {\em repeat} of $u$, respectively. 

As there are two paths of length 2 from $u$ to $r(u)$, there are also two paths of length 2 from $r(u)$ to $u$, so that $r(r(u)) = u$. Similarly, as there is no path of length $\leq 2$ from $u$ to $o(u)$, there are no paths of length $\leq 2$ from $o(u)$ to $u$, implying that $o(o(u)) = u$. Hence both mappings are involutions ($r^2=o^2=id$) over the set of non-central vertices of the graph, which immediately implies that there must be an even number of non-central vertices. Let $\R$ and $\O $ be the binary matrices representing these mappings, that is, $\R_{uv}=1$ if and only if $r(u)=v$ and $\O_{uv}=1$ if and only if $o(u)=v$ (note that to avoid confusion with the zero matrix, we reserve the bold $\O $ for the outlier matrix). These matrices are clearly permutation matrices over the set of non-central vertices. Since radial Moore graphs have both central and non-central vertices, $\R$ and $\O$ can be naturally extended to the block matrices $\R^+$ and $\O^+$ acting not only over non-central vertices but over all the vertices of the graph.
\[
\begin{array}{cc}
\R^+=\left(
\begin{array}{c|c}
0 & 0 \\
\hline
0 & \R
\end{array}\right),
&
\O^+=\left(
\begin{array}{c|c}
0 & 0 \\
\hline
0 & \O
\end{array}\right),
\end{array}
\]
where the $0$ blocks correspond to the central vertices of $G$. We will call $\R^+$ and $\O^+$ the {\em extended repeat} and {\em extended outlier} matrices, respectively.

\begin{proposition}\label{prop:outrep}
Let $\A$ be the adjacency matrix of a $\pm 1$-radial Moore graph $G$ of degree $d \geq 3$ and radius $2$. Then, $F_2(\A)=\J+\R^+-\O^+$ where $\R^+$ and $\O^+$ are the extended repeat and outlier matrices, respectively. 
\end{proposition}
\begin{proof}
Recall that $F_2(\A)$ gives the number of non-backtracking walks of length $\leq 2$ between any pair of vertices in $G$. Hence, by the definition of a $\pm 1$-radial Moore graph, we have that 
\begin{equation}\label{eq:f2a}
F_2(\A)_{uv}=\left\{\begin{array}{ll}
2 & \textrm{if} \ v=r(u); \\
0 & \textrm{if} \ v=o(u); \\
1 & \textrm{otherwise,}
\end{array}\right.
\end{equation}
which is equivalent to $F_2(\A)=\J+\R^+-\O^+$ where $\R^+$ and $\O^+$ are the extended repeat and outlier matrices, respectively. 

\end{proof}

We now derive more detailed results on the spectra of the adjacency matrix $\A$ of a $\pm 1$-radial Moore graph of radius $2$. In general, for a given non-central vertex $u$ of $G$, the list \[ u,r(u),o(u),r(o(u)),o(r(u)),o(r(o(u))),r(o(r(u))),\ldots \] could contain many or perhaps all of the non-central vertices of $G$. Consider the ordered list consisting of $u$ itself, the repeat of $u$, the outlier of $u$ and the repeat of the outlier of $u$, that is, $(u,r(u),o(u),r(o(u)))$. It is easily seen that $r(o(u))$ is distinct from the three vertices $u,r(u),o(u)$; since there are no selfrepeats, $r(o(u)) \not = o(u)$, if $r(o(u)) = r(u)$, then we would have $u = o(u)$, and finally if $r(o(u)) = u$, then we would have $r(u) = o(u)$. Due to Equation~\eqref{eq:f2a}, the entries of the matrix $F_2(\A)$ for these four vertices are given by
$$
\begin{array}{c|cccc}
 & u & r(u) & o(u) & r(o(u))  \\
\hline
u & 1 & 2 & 0 & 1 \\
r(u) & 2 & 1 & * & * \\
o(u) & 0 & * & 1 & 2 \\
r(o(u)) & 1 & * & 2 & 1 \\
\end{array}
$$
where the $*$ symbol denotes an unknown value from the set $\{0,1,2\}$. We will study $\pm 1$-radial Moore graphs with a special property that allows us to fill in the remaining gaps in this table and reduces the above list of vertices obtained from $u$ by applying the repeat and outlier functions to a list with just four elements.

\begin{definition}
    A $\pm 1$-radial Moore graph is \emph{commutative} if its repeat and outlier matrices commute, i.e. $\R\O = \O\R$.
\end{definition}

When a $\pm 1$-radial Moore graph is commutative, we have that $r(o(u))=o(r(u))$ for all non-central vertices. Hence the list of vertices that can be obtained by applying the repeat and outlier functions to a non-central vertex $u$ reduces to the four vertices $u,r(u),o(u),r(o(u)) = o(r(u))$ considered in the table. As there is exactly one repeat and one outlier per vertex, this means that the remaining unknown entries in the table are determined, giving the full relationship between these four vertices in $F_2(\A)$ as
\begin{equation}\label{Smat}
\begin{array}{c|cccc}
 & u & r(u) & o(u) & r(o(u))  \\
\hline
u & 1 & 2 & 0 & 1 \\
r(u) & 2 & 1 & 1 & 0 \\
o(u) & 0 & 1 & 1 & 2 \\
r(o(u)) & 1 & 0 & 2 & 1 \\
\end{array}
\end{equation}

Note that the mapping $q(u):=r(o(u))=o(r(u))$ is well defined only for the set of non-central vertices. However, it can be also extended to all the vertices of the graph, as we did above for the repeat and outlier mappings, but here by fixing the set of central vertices, that is,
\[
\begin{array}{c}
\Q=\left(
\begin{array}{c|c}
\I & 0 \\
\hline
0 & \R\O
\end{array}\right)
=\left(
\begin{array}{c|c}
\I & 0 \\
\hline
0 & \O\R
\end{array}\right).
\end{array}
\]
It turns out that this extended mapping is an automorphism of $G$, as the next proposition states.

\begin{proposition}\label{prop:qauto}
Let $G$ be a commutative $\pm 1$-radial Moore graph. The following conditions hold:
\begin{itemize}
    \item[a)] The mapping $\Q$ defined above is an automorphism of $G$.
    \item[b)] Every non-central vertex $u$ of $G$ either has no central neighbours if $u \sim q(u)$ or has exactly one central neighbour if $u \not \sim q(u)$.
\end{itemize}
\end{proposition}
\begin{proof}
a) Recall that $\R$ and $\O$ are involutions over the set of non-central vertices, so $\R^2=\O^2=\I$. Therefore their corresponding extended matrices $\R^+$ and $\O^+$ satisfy
\[
(\R^+)^2=(\O^+)^2=\left(
\begin{array}{c|c}
0 & 0 \\
\hline
0 & \I
\end{array}\right)=
\I - 
\left(
\begin{array}{c|c}
\I & 0 \\
\hline
0 & 0
\end{array}\right)= \I-
\I_C,
\]
where $\I_C$ stands for the identity matrix over the set of central vertices. Similarly,
\[
(\R^+\O^+)=\left(
\begin{array}{c|c}
0 & 0 \\
\hline
0 & \R\O
\end{array}\right)=
\Q- 
\left(
\begin{array}{c|c}
\I & 0 \\
\hline
0 & 0
\end{array}\right)= \Q -
\I_C,
\]
and the same is obtained for $\O^+\R^+$. This means
\[
(\R^+ -\O^+)^2= 2(\I-\I_C)-2(\Q-\I_C)=2(\I-\Q),
\]
that is, $\Q=\I-\frac 12 (\R^+-\O^+)^2$. Besides, since $\A$ commutes with the matrix $F_2(\A)$ and with $\J$, by Proposition~\ref{prop:outrep} we have $\A(\R^+ -\O^+) = (\R^+ - \O^+)\A$, and as a consequence, $\A\Q=\Q\A$, so that $\Q$ is an automorphism of $G$. \\

b) Let $u$ be a non-central vertex of $G$. Then $q(u)=r(o(u))=o(r(u))$ is distinct from $u,r(u)$ and $o(u)$. Suppose that $v_1$ is a central vertex adjacent to $u$. If $u \sim q(u)$, then since $u \sim v_1$ and $\Q$ is an automorphism, then $q(u) \sim q(v_1)$. $\Q$ fixes the central vertices, so $q(v_1)=v_1$ and as a consequence the subgraph induced by the set of vertices $\{u,q(u),v_1\}$ would be a triangle in $G$, which is impossible. 

Suppose now that $u \not \sim q(u)$. Since $q(u)$ is neither the repeat nor the outlier of $u$, $u$ and $q(u)$ have a unique common neighbour, call it $w$. As $Q$ is an involutory automorphism, $q(w)$ is also a common neighbour of $u$ and $q(u)$. By uniqueness of the common neighbour of $u$ and $q(u)$, we must have $q(w)=w$, and hence $w$ is a central vertex. Moreover, every central neighbour of $u$ is also a neighbour of $q(u)$. Therefore $w$ is the unique central neighbour of $u$. 
\end{proof}

\section{Existence of commutative $\pm 1$-radial Moore graphs with radius two}

Let us denote by $\S$ the $4\times4$ matrix given in Matrix~\eqref{Smat} above. We may index the matrix $\A$ by putting in the first $c$ rows the central vertices followed by the non-central ones according to the list  $(u,r(u),o(u),r(o(u)))$ for each non-central vertex $u$. Then, we have that $F_2(\A)$ is the matrix $\J_S$ where
\[\J_S=\begin{pNiceArray}{ccc|ccccc}[margin,last-col]
1         & \Ldots & 1        & 1                                         &           & \Ldots   &                                    & 1 &\Block{3-1}{\quad c} \\
\Vdots &           & \Vdots & \Vdots                                 &           &            &                                     &\Vdots\\
1         & \Ldots & 1        & 1                                         &           &  \Ldots  &                                    &1 \\

\hline

1         & \Ldots & 1        & \Block[draw=black]{2-2}{ \S } &          &  1 &\Ldots                                    &1&\Block{3-1}{} \\
 &           &  &                                             &           &  &              \Ddots                              &\Vdots&\\
\Vdots &           & \Vdots &    1                                         &           &  \ddots&                                            &1&\\

&           &  & \Vdots                                 &      \Ddots      &  & \Block[draw=black]{2-2}{ \S }  & &\\
1 & \Ldots & 1 & 1 & \Ldots &1&&&\\
\CodeAfter
\SubMatrix{.}{1-1}{3-8}{\rbrace}[xshift=4mm]
\UnderBrace[shorten,yshift=1.5mm]{8-1}{8-3}{c}
\end{pNiceArray},
\]
and $\S=
\begin{pNiceMatrix}
1 & 2  & 0 & 1 \\
2 & 1 & 1 & 0\\
0 & 1 & 1 & 2 \\
1 & 0 & 2 & 1  \\
\end{pNiceMatrix}
$. In particular, the order $1+d^2$ of any commutative $\pm 1$-radial Moore graph of radius $2$, degree $d$, having $c$ central vertices, must satisfy 
\begin{equation}\label{eq:num}
1+d^2=c+4t, 
\end{equation}
where $t \geq 1$ is the number of blocks of vertices $\{ u,r(u),o(u),r(o(u))\} $.

\begin{proposition}\label{prop2}
Let $\A$ be the adjacency matrix of a commutative $\pm 1$-radial Moore graph of radius $2$ and degree $d\geq 3$, having $c \geq 1$ central vertices. Then, the characteristic polynomial of $F_2(\A)$ is 
\[
\Phi(F_2\left(\A\right))=(x-(1+d^2))x^{c+2t-1}(x-2)^t(x+2)^t,
\]
for some positive integer $t$. 
\end{proposition}
\begin{proof}
Let
$$\S(x)=
\begin{vNiceMatrix}
1 -x& 2  & 0 & 1 \\
2 & 1-x & 1 & 0\\
0 & 1 & 1-x & 2 \\
1 & 0 & 2 & 1-x  \\
\end{vNiceMatrix}
$$
be the characteristic polynomial of the block $\S$.
Then the characteristic polynomial $C(x)$ of $F_2(\A)$ is 
$$C(x)=\begin{vNiceArray}{ccc|ccccc}[margin,last-col]
1 -x        & \Ldots & 1        & 1                                         &           & \Ldots   &                                    & 1 &\Block{3-1}{\quad c} \\
\Vdots &           & \Vdots & \Vdots                                 &           &            &                                     &\Vdots\\
1         & \Ldots & 1 -x       & 1                                         &           &  \Ldots  &                                    &1 \\

\Hline

1         & \Ldots & 1        & \Block[draw=black]{2-2}{ \S (x)} &          &  1 &\Ldots                                    &1&\Block{3-1}{} \\
 &           &  &                                             &           &  &              \Ddots                              &\Vdots&\\
\Vdots &           & \Vdots &    1                                         &           &  \ddots&                                            &1&\\

 &           &  & \vdots                                 &      \Ddots      &  & \Block[draw=black]{2-2}{ \S(x) }  & &\\
1 & \Ldots & 1 & 1 & \Ldots &1&&&\\
\CodeAfter
\SubMatrix{.}{1-1}{3-8}{\rbrace}[xshift=4mm]
\UnderBrace[shorten,yshift=1.5mm]{8-1}{8-3}{c}
\end{vNiceArray}$$

\hspace{1cm}

$$=(1+d^2-x)\begin{vNiceArray}{cccc|ccccc}[margin,last-col]
1         & \Ldots && 1        & 1                                         &           & \Ldots   &                                    & 1 &\Block{4-1}{\quad c} \\
1         &  1-x   &&1     & 1                                         &           & \Ldots   &                                    & 1 &\\

\Vdots &    &\ddots    & \Vdots & \Vdots                                 &           &            &                                     &\Vdots\\
1         & \Ldots && 1 -x       & 1                                         &           &  \Ldots  &                                    &1 \\

\Hline

1         & \Ldots && 1        & \Block[draw=black]{2-2}{ \S(x)} &          &  1 &\Ldots                                    &1&\Block{3-1}{} \\
&           &&  &                                             &           &  &              \Ddots                              &\Vdots&\\
\Vdots &           && \Vdots &    1                                         &           &  \ddots&                                            &1&\\

 &           &&  & \Vdots                                 &      \Ddots      &  & \Block[draw=black]{2-2}{ \S(x) }  & &\\
1 & \Ldots && 1 & 1 & \Ldots &1&&&\\
\CodeAfter
\SubMatrix{.}{1-1}{4-9}{\rbrace}[xshift=4mm]
\UnderBrace[shorten,yshift=1.5mm]{9-1}{9-4}{c}
\end{vNiceArray}$$

\hspace{1cm}

$$=(1+d^2-x)\begin{vNiceArray}{cccc|ccccc}[margin,last-col]
1         & \Ldots && 1        & 1                                         &           & \Ldots   &                                    & 1 &\Block{4-1}{\quad c} \\
0         &  -x   &&0     & 0                                         &           & \Ldots   &                                    & 0 &\\

\Vdots &    &\ddots    & \Vdots & \Vdots                                 &           &            &                                     &\Vdots\\
0         & \Ldots &&  -x       & 0                                         &           &  \Ldots  &                                    &0 \\

\Hline

0         & \Ldots && 0        & \Block[draw=black]{2-2}{ \S_0 (x)} &          &  0 &\Ldots                                    &0&\Block{3-1}{} \\
 &           &&  &                                             &           &  &              \Ddots                              &\Vdots&\\
\Vdots &           && \Vdots &    0                                         &           &  \ddots&                                            &0&\\

 &           &&  & \Vdots                                 &      \Ddots      &  & \Block[draw=black]{2-2}{  \S_0(x) }  & &\\
0 & \Ldots && 0 & 0 & \Ldots &0&&&\\
\CodeAfter
\SubMatrix{.}{1-1}{4-9}{\rbrace}[xshift=4mm]
\UnderBrace[shorten,yshift=1.5mm]{9-1}{9-4}{c}
\end{vNiceArray},$$
\hspace{1.5cm}
\newline
\newline
and we deduce that $C(x)=(1+d^2-x)(-x)^{c-1}\lvert \S_0(x)\rvert^t$, where

$$ \S_0(x) =
\begin{vNiceMatrix}[r]
 -x& 1  & -1 & 0 \\
1 & -x & 0 & -1\\
-1 & 0 & -x & 1 \\
0 & -1 & 1 & -x  \\
\end{vNiceMatrix}.
$$
But the columns of $\S_0(x)$ add up to $-x$, so clearly 
$$\S_0(x)=-x\begin{vNiceMatrix}[r]
 1& 1  & 1 & 1 \\
1 & -x & 0 & -1\\
-1 & 0 & -x & 1 \\
0 & -1 & 1 & -x  \\
\end{vNiceMatrix}
=-x\begin{vNiceMatrix}[r]
 1& 1  & 1 & 1 \\
0 & -x-1 & -1 & -2\\
0 & 1 & 1-x & 2 \\
0 & -1 & 1 & -x  \\
\end{vNiceMatrix}$$
$$=x\begin{vNiceMatrix}[r]
  1+x & 1 & 2\\
 1 & 1-x & 2 \\
 -1 & 1 & -x  \\
\end{vNiceMatrix}
=x\begin{vNiceMatrix}[r]
  x & x & 0\\
 1 & 1-x & 2 \\
 -1 & 1 & -x  \\
\end{vNiceMatrix}
=x^2\begin{vNiceMatrix}[r]
  1 & 1 & 0\\
 1 & 1-x & 2 \\
 -1 & 1 & -x  \\
\end{vNiceMatrix}
$$
$$=x^2\begin{vNiceMatrix}[r]
  1 & 1 & 0\\
 0 & 0-x & 2 \\
 0 & 2 & -x  \\
\end{vNiceMatrix} =x^2(x-2)(x+2),
$$
and therefore, taking the monic characteristic polynomial, 
$$\Phi(F_2(\A))=(x-(1+d^2))x^{c+2t-1}(x-2)^t(x+2)^t,$$ as claimed.
\end{proof}

Notice that on each four element orbit $\{u,r(u),o(u),q(u)\}$, the matrix $F_2(\A) -\J$ has eigenvalues $-2,0,0,2$ (due to the characteristic polynomial of $S_0(x)$). The relationship of these four vertices in $\Q$ produces  
\begin{equation}\label{Smat2}
\begin{array}{c|cccc}
 & u & r(u) & o(u) & q(u)  \\
\hline
u & 0 & 0 & 0 & 1 \\
r(u) & 0 & 0 & 1 & 0 \\
o(u) & 0 & 1 & 0 & 0 \\
q(u) & 1 & 0 & 0 & 0 \\
\end{array}
\end{equation}
since for instance $q(r(u))=o(r(r(u))=o(u)$. This matrix has eigenvalues $-1,-1,1,1$. So, the characteristic polynomial of $\Q$ is:
$$
\Phi(\Q)=(x-1)^{c+2t}(x+1)^{2t}.
$$
Moreover, the $-1$-eigenspace of $\Q$ is the direct sum of the $2$ and $-2$ eigenspaces of $F_2(\A)$, each of dimension $t$. \\

We obtain information on the characteristic polynomial of $\A$ through the polynomial $F_2(x)=x^2+x+(1-d)$. In fact, the characteristic polynomial of $\A$ has the factor $(x-d)^1$ (recall that $G$ is $d$-regular) which corresponds to $(x-(1+d^2))^1$ in $F_2(\A)$ since $F_2(d)=1+d^2$. More generally, the characteristic polynomial of $\A$ depends on the factorisation in $\mathbb{Q}[x]$ of the polynomials 
$$
\begin{array}{c}
p_1(x)=x^2+x+(1-d), \\p_2(x)=x^2+x-(1+d), \\p_3(x)=x^2+x+(3-d),
\end{array}
$$ 
corresponding respectively to $F_2(x)=0$, $F_2(x)=2$ and $F_2(x)=-2$ (roots of the characteristic polynomial of $\J_S$). Moreover, according to the multiplicity of these polynomials in the characteristic polynomial of $\A$, we derive necessary conditions for the existence of $\pm 1$-radial Moore graphs of radius $2$. Before that, we need some extra information about the traces of the powers of the adjacency matrix $\A$. They can be obtained by counting the number of closed walks of given length rooted at any vertex. Clearly $\tr(\A)=\tr(\A^3)=0$, since the graph does not contain either loops or triangles by definition. Each vertex has degree $d$, so the number of closed walks of length $2$ at any vertex is simply $d$, and hence $\tr(\A^2)=d(d^2+1)=d^3+d$.

\begin{remark}\label{prop:traces}
Let $\A$ be the adjacency matrix of a $\pm 1$-radial Moore graph of radius $2$ and degree $d\geq 3$, having $c \geq 1$ central vertices. Then,
$$
\tr(\A)=\tr(\A^3)=0, \quad \tr(\A^2)=d^3+d. 
$$
\end{remark}

The next lemma shows a necessary condition, involving the degree $d$, for the existence of these extremal graphs. It is a key result for obtaining the complete enumeration of commutative $\pm 1$-radial Moore graphs of radius two.
\begin{lemma}\label{lem:thelemma}
If a commutative \(\pm1\)-radial Moore graph of radius two and degree \(d\geq3\) exists, then the following conditions hold:
\begin{itemize}
    \item[a)] \(4d-3\) is a perfect square,
    \item[b)] \(4d+5\) is not a perfect square,
    \item[c)] $d=\ell^2-\ell+1$ for some $\ell\geq2$.
\end{itemize}
\end{lemma}

\begin{proof}
Let $\A$ be the adjacency matrix of a $\pm 1$-radial Moore graph of radius $2$ and degree $d\geq 3$ having $c \geq 1$ central vertices. The discriminants of the polynomials $p_i(x)$ are given by $$\Delta_i=4d-p_i\, \text{ for } i\in \{1,2,3\}, \text{ where } p_1=3,\, p_2=-5,\, p_3=11.$$ 
Suppose that \(\Delta_1=4d-3\) is not a square. Then \(p_1(x)\) is irreducible, and as a consequence, it appears as a factor of $\Phi(\A)$ with associated multiplicity \(\frac{c+2t-1}{2}\) (corresponding to the factor $x^{c+2t-1}$ in $\Phi(F_2(\A))$). So $c+2t-1$ must be even and thus \(c\) is odd. Using Equation~\eqref{eq:num} we find that $d$ is even. But for even \(d\),
\[
4d-3\equiv4d+5\equiv4d-11
\equiv5\pmod8.
\]
Hence, neither the other discriminants $\Delta_2$ nor $\Delta_3$ can be squares. All three quadratic polynomials $p_1(x),p_2(x)$ and $p_3(x)$ are therefore irreducible. Hence,
\[
\Phi(\A)=(x-d)p_1(x)^{c+2t-1 \over 2}p_2(x)^{t \over 2}p_3(x)^{t \over 2}.
\]
Since  $\tr(\A)=0$, we have  $0=d+(-1)(\frac{c+2t-1}{2})+(-1)\frac{t}{2}+(-1)\frac{t}{2}$, and then $0=2d-4t-c+1$. Using Equation~\eqref{eq:num} again we obtain $0=2d-d^2$ and then $d=0$ or $d=2$, which is impossible. Moreover, if some $\Delta_i$ is a square then it must be an odd square because all the $p_i$ are odd.  If this is the case, then there is $t_i\in \mathbb{Z}$ such that 
\begin{equation}\label{eq:delta}
\Delta_i=4d-p_i=(2t_i-1)^2=4t_i^2-4t_i+1.    
\end{equation}
Then $$4d=4t_i^2-4t_i+1+p_i=
\left\{
\begin{array}{c}
4(t_1^2-t_1+1),\\
4(t_2^2-t_2-1),\\
4(t_3^2-t_3+3),
\end{array}
\right.$$
and we deduce that $d$ has the form 
$$d=\left\{
\begin{array}{c}
t_1^2-t_1+1=t_1(t_1-1)+1,\\
t_2^2-t_2-1=t_2(t_2-1)-1,\\
t_3^2-t_3+3=t_3(t_3-1)+3
\end{array}
\right.$$
in each case respectively, implying that $d$ is odd in all cases. Moreover, in particular we have $d=\ell^2-\ell +1$, since $\Delta_1$ is a perfect square. Finally, suppose $\Delta_2=4d+5$ is a perfect square, let $s_i=2t_i-1$  in Equation~\eqref{eq:delta}. Then $\Delta_1=s_1^2$ and $\Delta_2=s_2^2$ and then $\Delta_2=\Delta_1+8$ implies $(s_2+s_1)(s_2-s_1)=8$. Hence $s_2=3$ and $s_1=1$ and therefore $4d+5=3^2$, which implies $d=1$.
\end{proof}

\begin{theorem}\label{th}
There is a unique commutative $\pm 1$-radial Moore graph $G$ of radius $2$, namely the graph $G_2$ depicted in Fig.~\ref{fig:enumeration_d3r2}.    
\end{theorem}
\begin{proof}
We derive conditions for the existence of the characteristic polynomial of the adjacency matrix $\A$ of a $\pm 1$-radial Moore graph of radius $2$ and degree $d\geq 3$ having $c \geq 1$ central vertices. We may assume that $\Delta_1=4d-3$ is a perfect square by Lemma~\ref{lem:thelemma}, so $p_1(x)$ is reducible. Moreover, 
$d=\ell^2-\ell +1$ and as a consequence $p_1(x)=x^2+x-\ell(\ell-1)=(x+\ell)(x+1-\ell)$. On the other hand, $\Delta_2=4d+5$ is not a perfect square, so $p_2(x)$ is irreducible. By Proposition~\ref{prop2}, every eigenvalue of $\A $ other than $d$ is a root of one of these three polynomials. We proceed by splitting the proof into two different cases, according to the reducibility of the polynomial $p_3(x)$. \\

{\em Case 1: $\Delta_3=4d-11$ is not a perfect square.}  Then the characteristic polynomial of $G$ would be 
    \[
    \Phi(\A)=(x-d)(x+\ell)^a(x+1-\ell)^bp_2(x)^{t \over 2}p_3(x)^{t \over 2},
    \]
where $a+b=c+2t-1$, $\ell>2$ ($\ell=2$ would imply $\Delta_3=1$) and $t$ is even. Now, we can compute the traces of the powers of $\A$ using the roots of this polynomial and compare them to the ones given by Remark \ref{prop:traces}. Notice that the sum of the roots of $p_2(x)$ and $p_3(x)$ is $-1$ in both cases, so the trace of this polynomial (the trace of $\A$) is $d+a(-\ell)+b(\ell-1)+(-1){t \over 2}+(-1){t \over 2}$. Moreover, the sum of the powers of the roots of $p_2(x)$ and $p_3(x)$ can be calculated using the well-known Newton-Girard formulas, resulting in the equations:
\[
\begin{array}{llr}
\tr(\A)=0 & \iff & d+a(-\ell)+b(\ell-1)-t=0, \\
\tr(\A^2)=d^3+d &\iff & d^2+a(-\ell)^2+b(\ell-1)^2+(2d-1)t=d^3+d, \\
\tr(\A^3)=0 & \iff & d^3+a(-\ell)^3+b(\ell-1)^3+(2-3d)t=0. \\
\end{array}
\]
From $\tr(\A)+\tr(\A^3)=0$ we obtain
\begin{equation}\label{eq:trA+trA3}
d+d^3+a(-\ell-\ell^3)+b((\ell-1)+(\ell-1)^3)+(1-3d)t=0.    
\end{equation}
Replacing $d+d^3$ by $\tr(\A^2)$ in~\eqref{eq:trA+trA3} and rearranging terms gives
\[
(\ell^3-\ell^2+\ell)a-b((\ell-1)^3+(\ell-1)^2+(\ell-1))+dt=d^2,
\]
which simplifies to $\ell a - (\ell-1)b+t=d$ (recall the identity $d=\ell^2-\ell+1$). Taking into account that $a+b=c+2t-1=d^2-2t$ (using $c+4t=d^2+1$), we obtain the system of equations:
\begin{equation}\label{eq:system}
\left\{
\begin{array}{rcl}
a + b + 2t & =&  d^2 \\
\ell a - (\ell-1)b+t & = & d,
\end{array}
\right.
\end{equation}
from which we obtain the identity $(1-2\ell)(a-b)=d^2-2d$. Taking into account that $d^2-2d=(\ell^2-\ell+1)(\ell^2-\ell-1)$ and $(a-b)$ must be an integer, we have that $(1-2\ell)$ must divide $(\ell^2-\ell+1)(\ell^2-\ell-1)$. Since $\gcd(\ell^2-\ell+1,\ell^2-\ell-1)=1$ it is not difficult to see that this divisibility condition only holds when $\ell=3$ or $8$, which corresponds to $d=7$ or $57$. Now recall that the $-1$-eigenspace of $\Q$ is the direct sum of the $2$ and $-2$ eigenspaces of $F_2(\A)$, each of dimension $t$, which corresponds to the eigenspaces given by the roots of $p_2(x)$ and $p_3(x)$. So the trace of $\A$ restricted to the $-1$-eigenspace of $\Q$ gives $-t$. Now from $\tr(\A)=0$ we get $\tr(\A\Q)=2t$. Indeed, if the traces of $\A$ on the $+1$ and $-1$ eigenspaces of $\Q$ are $a_{+1}$ and $a_{-1}$, then $a_{-1}=-t$, $a_{+1}+a_{-1}=0$, and $\tr(\A\Q)=a_{+1}-a_{-1}=2t$. On the other hand, this number is twice the number of adjacent pairs $\{u,q(u)\}$. Therefore, exactly $t$ of the $2t$ such pairs are adjacent. By Proposition \ref{prop:qauto} b), each of the other $t$ pairs gives exactly two edges between the set of central vertices ($C$) and non-central ones ($NC$) of $G$. Let us denote this number by $m_G(C,NC)=2t$. 
Now, let us denote by $H$ the subgraph of $G$ induced by the set of central vertices, that is, $H=G[C]$. This graph has $c$ vertices and notice that since $\sum_{v\in C} d_G(v)=\sum_{v \in C} d_H(v)+m_G(C,NC)$, we obtain
\begin{equation}\label{deg1}
\sum_{v\in C} d_H(v)=dc-2t=\frac{(2d+1)c-(d^2+1)}{2}
\end{equation}
On the other hand, any two central vertices are at distance at most two in $G$. By Proposition~\ref{prop:qauto} b), they cannot have a common non-central neighbour; hence they are at distance at most two in $H$. Moreover, $H$ is triangle-free and has no $4$-cycles, because no central vertex lies on a $4$-cycle. Thus the paths of length one or two in $H$ from a fixed vertex reach every other vertex exactly once. Equivalently,
\[
d_H(v)+\sum_{u\in N_H(v)}(d_H(u)-1)=c-1,
\]
and therefore, for every $v\in C$, we have that $\sum_{u\in N_H(v)}d_H(u)=c-1$. Summing over $v$ yields
\begin{equation}\label{deg2}
\sum_{v\in C}d_H(v)^2=c(c-1).
\end{equation}
By Cauchy--Schwarz, Equations~\eqref{deg1} and~\eqref{deg2} imply
\[
\bigl((2d+1)c-d^2-1\bigr)^2\le4c^2(c-1).
\]
Rearranging and factorising gives
\[
(d^2+1-c)\bigl(4c^2-(4d+1)c+d^2+1\bigr)\le0.
\]
Since $d^2+1-c=4t>0$ (Equation~\eqref{eq:num}), we obtain
\begin{equation}\label{eq:bound}
4c^2-(4d+1)c+d^2+1\le0.
\end{equation}
In the case $d=7$, we obtain $4c^2-29c+50\le0$, which only happens for $c=3$ or $c=4$, but in both cases, replacing these values in Equation~\eqref{eq:num} gives a non-integer value of $t$, which is impossible. For the last case $d=57$, Equation~\eqref{eq:bound} is satisfied for $26\le c\le31$; since $t$ is even, Equation~\eqref{eq:num} shows that the only feasible value is $t=806$ when $c=26$. But in this case, we would have $m_G(C,NC)=2t=1612$. Using the relationship
\[
\sum_{v\in C} d_G(v)=\sum_{v \in C} d_H(v)+m_G(C,NC)
\]
again and taking into account that $\sum_{v\in C} d_G(v)=57\cdot26=1482$, we would obtain $\sum_{v \in C} d_H(v)=-130$, which is impossible. \\

{\em Case 2: $\Delta_3=4d-11$ is a perfect square.} Let $s_i=2t_i-1$ in Equation~\eqref{eq:delta}. From $\Delta_1=s_1^2$ and $\Delta_3=s_3^2$ we obtain $s_1=3$ and $s_3=1$, implying that $4d-3=3^2$, so that $d=3$. The complete enumeration of radial Moore graphs of radius $2$ is known for $d=3$ (see~\cite{CCEGL2010}) and it is easy to see that $G_2$ is the only one satisfying the $1$-outlier property. Moreover, the characteristic polynomial for a graph $G$ in this case is
    \[
    \Phi(\A
    )=(x-d)(x-\alpha_1)^{a_1}(x-\beta_1)^{b_1}p_2(x)^{t \over 2}(x-\alpha_3)^{a_3}(x-\beta_3)^{b_3},
    \]
    where $p_1(x)=(x-\alpha_1)(x-\beta _1)$, $p_3(x)=(x-\alpha_3)(x-\beta_3)$, $a_1+b_1=c+2t-1$ and $a_3+b_3=t$. This is precisely the characteristic polynomial of $G_2$ for $d=3$, $a_3=b_3=1$, $a_1=t=c=2$ and $b_1=3$, that is, $$\Phi(\A_2)=(x-3)(x+2)^2(x-1)^3(x^2+x-4)x(x+1).$$ Hence this case leads to $G_2$. It is also straightforward to verify that $G_2$ is commutative.
\end{proof}

\section{Conclusion}

In this paper we introduced a new family of extremal graphs close to Moore graphs. These graphs are radial Moore graphs with the property that every non-central vertex has a unique vertex at maximum distance. This simple property is related to the matrix equation $F_2(\A)=\J$ that every adjacency matrix $\A$ of a Moore graph satisfies. Therefore, we derive necessary conditions for the existence of these combinatorial objects from the spectral point of view. \\

We would like to point out that the commutativity condition $\R\O=\O\R$ is a necessary condition to obtain the structure of the matrix $F_2(\A)$. We thought that this commutative property could be proved through arguments involving only the structure of the $\pm 1$-radial Moore graph itself, but we did not succeed in this task, except for small degrees. So, there could exist $\pm 1$-radial Moore graphs for which this commutativity property does not hold, although we were unable to find an example.

\begin{problem}
Are all $\pm 1$-radial Moore graphs commutative? 
\end{problem}

\section*{Acknowledgments}
The authors reviewed a draft of this article using ChatGPT (GPT-6.2), which suggested various ways to strengthen our arguments, in particular how to rule out the cases $d = 7,57$ in Theorem 3.1. The article was written entirely by the authors, who take responsibility for its contents. \\
The spanish authors belong to the project PID2025-171721NB-I00 funded by MICIU/AEI/10.13039/501100011033 and by ERDF,EU.


\end{document}